\newcommand{\mytitle}{Relaxation-Aware Artificial Neural Network Training for Deterministic Global Optimization}
\newcommand{\myshorttitle}{Relaxation-Aware ANN Training for DGO}
\newcommand{\mykeywords}{Hybrid Modeling, Artificial Neural Networks, Deterministic Global Optimization, McCormick Relaxations}
\newcommand{\myauthor}{
    Jannik T. Lüthje$^{\dagger}$,
    Alexander Mitsos$^{\ddagger,\dagger,\S,*}$
}
\newcommand{\myauthorshort}{J. Lüthje and A. Mitsos}

\documentclass[a4paper]{article}
\usepackage[T1]{fontenc}                                
\usepackage[english]{babel}                             
\usepackage{mlmodern}
\usepackage{amsmath}
\usepackage{amssymb}
\usepackage{amsthm}
\usepackage{mathtools}
\usepackage{graphicx}
\usepackage{booktabs}
\usepackage{multirow}
\usepackage{subcaption}
\usepackage{supertabular}
\usepackage{array}
\usepackage{longtable}
\usepackage{tabularx}
\usepackage{todonotes}
\usepackage{letltxmacro}
\usepackage{etoolbox}
\usepackage{fancyhdr}                                   
\usepackage{setspace}                                   
\usepackage{lineno}                                     
\usepackage{lastpage}                                   
\usepackage{rotating}                                   
\usepackage[sort&compress,square,comma,numbers]{natbib} 
\newif\ifshownotes                                      

\usepackage{pdflscape}                                     

\shownotesfalse                                       

\LetLtxMacro\oldtodo\todo                               

\renewcommand{\todo}[1]{
    \ifshownotes
        \oldtodo[color=orange]{\textbf{ToDo:} #1}\noindent%
        \ignorespaces%
    \fi%
}

\usepackage[
    pdftitle={\mytitle},
    pdfauthor={\myauthorshort},
    pdfkeywords={\expandafter\string\mykeywords},
    colorlinks=true,
    citecolor=blue,
    linkcolor=blue,
    filecolor=black,
    menucolor=black,
    runcolor=black,
    urlcolor=blue,
    pdfborder={0 0 0},                                  
    pdfstartview=FitH,                                  
    pdfpagelabels=true,                                 
    pdfpagemode=UseOutlines,                            
    bookmarksopen=false,                                
    pdfdisplaydoctitle=true                             
]{hyperref}
\usepackage{doi}
\usepackage{cleveref}

\crefname{problem}{problem}{problems}
\Crefname{problem}{Problem}{Problems}
\creflabelformat{problem}{(#2#1#3)}
\crefname{property}{property}{properties}
\Crefname{property}{Property}{Properties}
\creflabelformat{property}{#2#1#3}

\crefname{section}{Section}{Sections}
\crefname{chapter}{Chapter}{Chapters}
\crefname{equation}{Eq.\!}{Eqs.\!}
\crefname{table}{Table}{Tables}
\crefname{figure}{Figure}{Figures}
\crefname{algorithm}{Algorithm}{Algorithms}

\crefname{lemma}{Lemma}{Lemmata}
\crefname{theorem}{Theorem}{Theorems}
\crefname{definition}{Definition}{Definitions}
\crefname{proposition}{Proposition}{Propositions}
\crefname{corollary}{Corollary}{Corollaries}
\crefname{assumption}{Assumption}{Assumptions}
\crefname{example}{Example}{Examples}
\crefname{notation}{Notation}{Notation}
\crefname{remark}{Remark}{Remarks}

\crefname{appendix}{Appendix}{Appendices}
\crefname{subappendix}{Appendix}{Appendices}
\crefname{subsubappendix}{Appendix}{Appendices}
\crefname{subsubsubappendix}{Appendix}{Appendices}

{
    \fancyhead[L]{\myshorttitle}
    \fancyhead[R]{\small{\textit{\the\day.\the\month.\the\year}}}
    \fancyfoot[L]{\copyright \small{\textit{The Author(s)}}}
    \fancyfoot[R]{Page \thepage\ of \pageref*{LastPage}}
}

\fancypagestyle{firststyle}{
    \fancyhead[L]{\copyright \small{\textit{The Author(s)}}}
    \fancyhead[R]{Page \thepage\ of \pageref*{LastPage}}
    \vspace*{-50pt} 
    \fancyfoot[L]{
        \footnotesize \rule{0.25\textwidth}{0.4pt} \newline
        $^{\dagger}$\SVT
        $^{\ddagger}$\JARACSD
        $^{\S}$\ICE
        $^*$ Corresponding author: A. Mitsos \newline
        \hphantom{$^*$} E-mail: {\hypersetup{linkcolor=., urlcolor=.}\href{mailto:amitsos@alum.mit.edu}{amitsos@alum.mit.edu}}
    }
    \fancyfoot[C]{}
    \fancyfoot[R]{}
}

\renewenvironment{abstract}{\noindent\textbf{Abstract:}}{}

\newcommand{\SVT}{
    \begin{footnotesize}
        Process Systems Engineering (AVT.SVT), RWTH Aachen University, 52074 Aachen, Germany
    \end{footnotesize}\\
}
\newcommand{\ICE}{
    \begin{footnotesize}
        Institute of Climate and Energy Systems: Energy Systems Engineering (ICE-1), Forschungszentrum J{\"u}lich GmbH, 52425 J{\"u}lich, Germany
    \end{footnotesize}\\
}
\newcommand{\JARACSD}{
    \begin{footnotesize}
        JARA-CSD, 52056 Aachen, Germany
    \end{footnotesize}\\
}

\usepackage{xcolor} 

\definecolor{rwth}{RGB}{0,84,159}
\definecolor{rwth-75}{RGB}{ 64 127 183}
\definecolor{rwth-50}{RGB}{142 186 229}
\definecolor{rwth-25}{RGB}{199 221 242}
\definecolor{rwth-10}{RGB}{232 241 250}

\definecolor{black}   {RGB}{  0   0   0}
\definecolor{black-75}{RGB}{100 101 103}
\definecolor{black-50}{RGB}{156 158 159}
\definecolor{black-25}{RGB}{207 209 210}
\definecolor{black-10}{RGB}{236 237 237}

\definecolor{magenta}   {RGB}{227   0 102}
\definecolor{magenta-75}{RGB}{233  96 136}
\definecolor{magenta-50}{RGB}{241 158 177}
\definecolor{magenta-25}{RGB}{249 210 218}
\definecolor{magenta-10}{RGB}{253 238 240}

\definecolor{yellow}   {RGB}{255 237   0}
\definecolor{yellow-75}{RGB}{255 240  85}
\definecolor{yellow-50}{RGB}{255 245 155}
\definecolor{yellow-25}{RGB}{255 250 209}
\definecolor{yellow-10}{RGB}{255 253 238}

\definecolor{petrol}   {RGB}{  0  97 101}
\definecolor{petrol-75}{RGB}{ 45 127 131}
\definecolor{petrol-50}{RGB}{125 164 167}
\definecolor{petrol-25}{RGB}{191 208 209}
\definecolor{petrol-10}{RGB}{230 236 236}

\definecolor{turkis}   {RGB}{  0 152 161}
\definecolor{turkis-75}{RGB}{  0 177 183}
\definecolor{turkis-50}{RGB}{137 204 207}
\definecolor{turkis-25}{RGB}{202 231 231}
\definecolor{turkis-10}{RGB}{235 246 246}

\definecolor{grun}   {RGB}{ 87 171  39}
\definecolor{grun-75}{RGB}{141 192  96}
\definecolor{grun-50}{RGB}{184 214 152}
\definecolor{grun-25}{RGB}{221 235 206}
\definecolor{grun-10}{RGB}{242 247 236}

\definecolor{maigrun}   {RGB}{189 205   0}
\definecolor{maigrun-75}{RGB}{208 217  92}
\definecolor{maigrun-50}{RGB}{224 230 154}
\definecolor{maigrun-25}{RGB}{240 243 208}
\definecolor{maigrun-10}{RGB}{249 250 237}

\definecolor{orange}   {RGB}{246 168   0}
\definecolor{orange-75}{RGB}{250 190  80}
\definecolor{orange-50}{RGB}{253 212 143}
\definecolor{orange-25}{RGB}{254 234 201}
\definecolor{orange-10}{RGB}{255 247 234}

\definecolor{rot}   {RGB}{204   7  30}
\definecolor{rot-75}{RGB}{216  92  65}
\definecolor{rot-50}{RGB}{230 150 121}
\definecolor{rot-25}{RGB}{243 205 187}
\definecolor{rot-10}{RGB}{250 235 227}

\definecolor{bordeaux}   {RGB}{161  16  53}
\definecolor{bordeaux-75}{RGB}{182  82  86}
\definecolor{bordeaux-50}{RGB}{205 139 135}
\definecolor{bordeaux-25}{RGB}{229 197 192}
\definecolor{bordeaux-10}{RGB}{245 232 229}

\definecolor{violett}   {RGB}{ 97  33  88}
\definecolor{violett-75}{RGB}{131  78 117}
\definecolor{violett-50}{RGB}{168 133 158}
\definecolor{violett-25}{RGB}{210 192 205}
\definecolor{violett-10}{RGB}{237 229 234}

\definecolor{lila}   {RGB}{122 111 172}
\definecolor{lila-75}{RGB}{155 145 193}
\definecolor{lila-50}{RGB}{188 181 215}
\definecolor{lila-25}{RGB}{222 218 235}
\definecolor{lila-10}{RGB}{242 240 247}                            
\usepackage[
    acronym,
    nonumberlist,
    nopostdot,
    nogroupskip,
    ]{glossaries}                                        
\glsenableentrycount                                    
\setacronymstyle{long-short}
\setglossarysection{section}
\glsdisablehyper
\let\ac\cgls
\let\Ac\cGls                    
\let\acp\cglspl                 
\let\acs\glsentryshort          
\let\acl\glsentrylong           
\newacronym{ann}{ANN}{artificial neural network}
\newacronym{avm}{AVM}{auxiliary variable method}
\newacronym{bnb}{B\&B}{branch-and-bound}
\newacronym{bpe}{BPE}{boiling point elevation}
\newacronym{cae}{CAE}{chlor-alkali electrolysis}
\newacronym{cop}{COP}{coefficient of performance}
\newacronym{cv}{CV}{coefficient of variation}
\newacronym{dgo}{DGO}{deterministic global optimization}
\newacronym{dsm}{DSM}{demand-side management}
\newacronym{efdm}{EFDM}{energy flexibility data model}
\newacronym{eos}{EoS}{equation of state}
\newacronym{fcr}{FCR}{frequency containment reserve}
\newacronym{fs}{FS}{full-space}
\newacronym{ga}{GA}{genetic algorithm}
\newacronym{gdp}{GDP}{gross domestic product}
\newacronym{gnn}{GNN}{graph neural network}
\newacronym{gwp}{GWP}{global warming potential}
\newacronym{hp}{HP}{heat pump}
\newacronym{hpc}{HPC}{high performance cluster}
\newacronym{htf}{HTF}{heat transfer fluid}
\newacronym{htp}{H2P}{heat to power}
\newacronym{lcoe}{LCOE}{levelized cost of electricity}
\newacronym{lcos}{LCOS}{levelized cost of storage}
\newacronym{lhs}{LHS}{Latin hypercube sampling}
\newacronym{lm}{LM}{Levenberg–Marquardt}
\newacronym{lmtd}{LMTD}{logarithmic mean temperature difference}
\newacronym{lp}{LP}{linear program}
\newglossaryentry{maingo}{
  name={MAiNGO},
  description={McCormick-based Algorithm for mixed-integer Nonlinear Global Optimization},
  first={MAiNGO (McCormick-based Algorithm for mixed-integer Nonlinear Global Optimization)},
  short={MAiNGO},
  text={MAiNGO},
  type=\acronymtype,                   
}
\newglossaryentry{melon}{
  name={MeLOn},
  description={Machine Learning models for Optimization},
  first={MeLOn (Machine Learning models for Optimization)},
  short={MeLOn},
  text={MeLOn},
  type=\acronymtype,                   
}
\newacronym{med}{MED}{multi-effect distillation}
\newacronym{milp}{MILP}{mixed-integer linear program}
\newacronym{minlp}{MINLP}{mixed-integer nonlinear program}
\newacronym{miqcqp}{MIQCQP}{mixed-integer quadratically constrained quadratic program}
\newacronym{ml}{ML}{machine learning}
\newacronym{mse}{MSE}{mean squared error}
\newacronym{msf}{MSF}{multi-stage flash}
\newacronym{mvr}{MVR}{mechanical vapor recompression}
\newacronym{nlp}{NLP}{nonlinear program}
\newacronym{nrtl}{NRTL}{non-random two-liquid model}
\newacronym{enrtl}{e-NRTL}{electrolyte non-random two-liquid model}
\newacronym{odp}{ODP}{ozone depletion potential}
\newacronym{orc}{ORC}{organic Rankine cycle}
\newacronym{pcm}{PCM}{phase-change material}
\newacronym{ptes}{PTES}{pumped thermal energy storage}
\newacronym{pth}{P2H}{power to heat}
\newacronym{relu}{ReLU}{rectified linear unit}
\newacronym{roi}{ROI}{return on investment}
\newacronym{rs}{RS}{reduced-space}
\newacronym{sic}{SIC}{specific investment cost}
\newacronym{sip}{SIP}{semi-infinite program}
\newacronym{soc}{SoC}{state of charge}
\newacronym{svm}{SVM}{support vector machine}
\newacronym{tac}{TAC}{total annual cost}
\newacronym{tes}{TES}{thermal energy storage}
\newacronym{tvc}{TVC}{thermal vapor compression}
\newacronym{wf}{WF}{working fluid}
\newacronym{zld}{ZLD}{zero liquid discharge}
\newacronym{ubd}{UBD}{upper bound}
\newacronym{lbd}{LBD}{lower bound}

\newacronym[\glslongpluralkey=Carnot batteries]{cb}{CB}{Carnot battery}
\newacronym[\glslongpluralkey=degrees of freedom]{dof}{DoF}{degree of freedom}
\newacronym[\glslongpluralkey=Gaussian processes]{gp}{GP}{Gaussian process}
\newacronym[\glslongpluralkey=round-trip efficiencies]{rte}{RTE}{round-trip efficiency}

\newcommand{\ann}{\text{\glsentryshort{ann}}}                              

\usepackage[stretch=10,shrink=10,babel=true]{microtype}
\usepackage{listings}
\usepackage{pgfplotstable}
\usepackage{pgfplots}
\usepackage{eurosym}
\pgfplotsset{compat=1.18}
\usetikzlibrary{shapes,arrows,positioning,calc,external}
\usepackage{makecell}

\usepackage[
    group-minimum-digits=6,
    exponent-product=\cdot,
    per-mode=symbol,
    range-phrase=--,
    range-units=single
]{siunitx}
\DeclareSIUnit{\bar}{\mbox{bar}}
\DeclareSIUnit{\feet}{\mbox{ft}}
\DeclareSIUnit{\sieuro}{\mbox{\euro}}
\DeclareSIUnit{\sidollar}{\mbox{\$}}
\DeclareSIUnit{\year}{\mbox{yr}}
\DeclareSIUnit{\inch}{\mbox{in}}

\usepackage[linesnumbered,ruled,vlined,procnumbered]{algorithm2e}
\usepackage{custom}

\usepackage{bm}

\begin{document}

\thispagestyle{firststyle}
\begin{flushleft}
    \begin{large}
        \textbf{\mytitle}
    \end{large}
\end{flushleft}
\myauthor
\ \\

\begin{abstract}
    \Gls{dgo} of hybrid mechanistic/data-driven models requires tight relaxations of both the mechanistic and data-driven model parts to be computationally feasible.
    Thus, methods to tighten relaxations of trained \glspl{ann} and modifications to the training procedure to obtain \glspl{ann} with tight relaxations have been proposed.
    However, \gls{ann} training uses local optimization methods.
    As a consequence, different training runs can result in \glspl{ann} that have a similar prediction accuracy, but differ vastly in relaxation tightness, even when the \ac{ann} structure and training data are identical.
    We first demonstrate this fact via illustrative examples and investigate its effect on the \ac{dgo} of these trained \acp{ann}.
    We propose a relaxation-aware training procedure in which we repeatedly train small \acp{ann} using a second-order training algorithm and compute a score representing the relaxation tightness for each trained \ac{ann}.
    It then selects the \glspl{ann} to be used in the optimization formulation based on this score.
    We apply the procedure to \acl{rs} hybrid models from literature and solve them to global optimality with our in-house open-source solver \acs{maingo}, demonstrating an average reduction in wall time required for the \gls{dgo} by a factor of \num{3.3}.
    \glsresetall
\end{abstract}

\glsresetall 
\section{Introduction}

Accurate optimization models may consider phenomena for which no model equations are available, which require computationally expensive simulations, or, in the case of global optimization, which result in weak relaxations.
In such cases, surrogate models, i.e., simple \ac{ml} models that map the input-output behavior, may be used \citep{mcbride2019overview}.
Many options exist for surrogate models, with \acp{ann} being a popular choice \citep{bishop2006pattern}.

However, replacing the entire optimization model with a single surrogate model may be intractable because a single surrogate model requires high complexity and large amounts of training data.
Thus, surrogate models are commonly used to replace only parts of the model, with mechanistic equations being used where appropriate.
This is then called a hybrid mechanistic/data-driven model. 
The requirements on the surrogate model are then quite different; simply said, simpler surrogate models suffice.

While the idea is not new in principle \citep[e.g.,][]{psichogios1992a, kahrs2007the}, it has become more common with recent advances in \ac{ml} techniques \citep{pistikopoulos2024advanced,bradley2022perspectives}.
As a consequence, optimizing trained surrogate models (often \acp{ann}), either as standalone \ac{ml} models or as embedded components of hybrid models, has attracted greater attention \citep{asprion2019gray,winz2021surrogate,ceccon2022omlt,zhang2024augmenting,schweidtmann2019deterministic}.

Optimization problems involving \acp{ann} are generally nonconvex or at least have nonconvex terms.
In the case of a nonconvex input-output relationship, an accurate representation by an ANN will also by necessity be nonconvex.
Even in the case of a convex input-output relation, intermediate terms are typically nonconvex: in the case of nonlinear activation functions, the function is by itself nonconcave and nonconvex. 
In the case of \ac{relu} or other piecewise linear activation functions, either integer variables are used, or the nonlinear convex function is multiplied by a negative weight, resulting in a nonconvex function.
Therefore, \ac{dgo} methods are needed to obtain global solutions reliably.
A central part of \ac{dgo} is constructing convex and concave relaxations of the model functions and, consequently, the embedded \acp{ann}.
\citet{mccormick1976computability} provides a procedure to construct relaxations for any factorable function.
When applied to an entire \ac{ann} without the introduction of intermediate variables (i.e., using a \ac{rs} formulation), this procedure makes \ac{dgo} with our in-house open-source solver \ac{maingo} tractable for reasonable-sized problems containing \acp{ann} \citep{schweidtmann2019deterministic}.
However, the computational performance of the \ac{dgo} depends strongly on the tightness of these relaxations, and in some cases, high computational requirements were observed.

To improve performance, initially, envelopes, i.e., the tightest possible relaxations, were implemented for the univariate $\tanh$ activation function and then propagated through the network as compositions of activation functions and affine pre-activation functions via the McCormick rules \citep{schweidtmann2019deterministic}.
Subsequent work has focused on tightening these relaxations, thereby improving computational performance.
For S-shaped activation functions (such as $\tanh$), envelopes were derived for the composition of the affine pre-activation function and the activation function \citep{carrasco2026tightening}.
\citet{witte2026deterministic} apply these tighter relaxations in \ac{dgo}, demonstrating a reduction in the number of \ac{bnb} iterations.
Beyond the relaxation formulation, the \ac{ann} architecture and training procedure also influence relaxation tightness.
Larger \acp{ann} (more layers and/or more neurons per layer), which are usually not required for the simple regression tasks in hybrid models, generally lead to weaker relaxations and thus worsen the computational performance of the \ac{dgo} \citep{schweidtmann2019deterministic,schweidtmann2019deterministicb,huster2019impact}.
In \citet{huster2019impact}, the authors apply Bayesian regularization, i.e., penalizing large weights and biases, during training to improve relaxation tightness.

In addition to continuously differentiable activation functions, the \ac{relu} activation function is commonly used.
An advantage of \ac{relu} networks in \ac{dgo} is that they can be represented exactly using an \ac{milp} formulation.
However, this formulation requires Big-$M$ constraints, which can make the \ac{dgo} challenging \citep{plate2026an}.
For such networks, \citet{lastrucci2027pruning} apply pruning to improve the computational efficiency of the \ac{dgo}.
Furthermore, \citet{tsay2026relaxationinformed} proposes relaxation-informed training of \ac{relu} \acp{ann} by incorporating specialized regularizers that penalize large Big-$M$ constants and \ac{lp} relaxation gaps directly into the loss function.

\Ac{ann} training is almost exclusively performed with local solvers, typically within one of the few standard machine learning packages \citep{abadi2016tensorflow,paszke2019pytorch}.
The final trained network thus depends on the random initialization of weights and biases, stochastic aspects of the training algorithm, stopping criteria, and the random split of the available data into training, validation, and test sets.
Consequently, training the same \ac{ann} architecture on the same data can yield networks differing in prediction accuracy and/or relaxation tightness.
To address variability in prediction performance, \citet{hansen1990neural} propose ensembles that combine multiple trained \acp{ann} into a single prediction model.
For \ac{dgo} with \acp{ann} embedded, \citet{schweidtmann2019deterministicb} repeat the training multiple times and select the network with the best prediction quality for the optimization formulation.
However, selecting among the repeated training runs based on the suitability to \ac{dgo} has not been considered.

In this work, we propose a simple yet effective relaxation-aware \ac{ann} training procedure that runs counter to the current trend of modifying the core training algorithm through changes to the loss function or structural modifications.
The central idea is to repeat the training of a given \ac{ann} architecture multiple times and select the final network based not only on predictive accuracy but also on relaxation tightness.
This approach is feasible because the \acp{ann} required for hybrid models are small and represent only a small part of the optimization model.
First, we present illustrative examples showing that \acp{ann} with the same architecture, trained on the same data and achieving similar \ac{mse} values, can exhibit vastly different relaxation tightness in \cref{sec:example}.
We then introduce the proposed relaxation-aware training procedure in \cref{sec:method}.
Afterward, we investigate its effectiveness for the \ac{dgo} of \acp{ann} and hybrid models with \acp{ann} embedded in \cref{sec:results}.
Finally, we summarize our findings and provide an outlook in \cref{sec:conclusion}.

\section{Illustrative Examples}\label{sec:example}

\begin{figure}[htbp]
    \centering
    \includegraphics{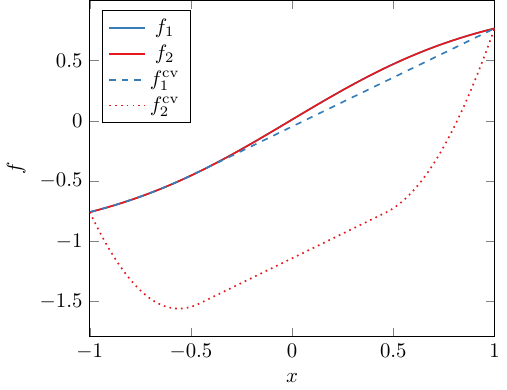}
    \caption{
        Function output and convex McCormick relaxation of $f_1$ and $f_2$ (defined in \eqref{eq:f1} and \eqref{eq:f2}) over $\left[-1,1\right]$.
        The outputs of $f_1$ and $f_2$ are indistinguishable in the plot, as the maximum absolute deviation between them is only \num{8.1e-5}.
        The relaxations are computed with a utility script of \ac{maingo}.
        }
    \label{fig:ANN_loose_tight}
\end{figure}

\acp{ann} with the same architecture and similar prediction quality can yield relaxations that differ strongly in tightness.
For this, let us consider a simple example of 2 functions that each represent an \ac{ann} consisting of a single hidden layer with 2 neurons using the $\tanh$ activation function:
\begin{align}
    f_1(x) & = 0.5\,\tanh (x+ \num{0.02}) + 0.5\,\tanh (x)\,, \quad                          & x \in \left[-1,1\right] \subset \mathbb{R}\,, \label{eq:f1} \\
    f_2(x) & = 11\,\tanh (x) - 10\,\tanh (x-\num[scientific-notation=false]{0.001})\,, \quad & x \in \left[-1,1\right] \subset \mathbb{R}\,. \label{eq:f2}
\end{align}
The maximum absolute deviation of the outputs of $f_1$ and $f_2$ over $\left[-1,1\right]$ is \num{8.1e-5}, which is negligible for most practical applications.
However, when computing the McCormick relaxations using envelopes for $\tanh$ \citep{schweidtmann2019deterministic} and the propagation rules as described by \citet{mccormick1976computability}, $f_2$ yields much looser relaxations, as shown in \cref{fig:ANN_loose_tight}.
This is because $f_2$ achieves its input-output behavior by subtracting 2 similar $\tanh$ terms with large constant factors.
The large constant factors amplify the gaps between the envelope and the $\tanh$ output, which the subtraction operation cannot reduce.
Comparing the functions only by their input-output behavior does not capture the influence these functions would have on the computational performance of the \ac{dgo}.
This example also shows how weight regularization \citep{danforesee1997gaussnewton,bishop2006pattern,huster2019impact} can improve relaxation tightness by penalizing large weights, as they occur in $f_2$.
Further, a similar input-output behavior could be achieved with a single neuron ($f_3 = \tanh(x+\num{0.01})$), highlighting the importance of small \ac{ann} sizes.

Next, we investigate a real-world example, in which we predict the saturated vapor enthalpy of water $h^{''}$ as a function of the pressure $p$.
For this, we train 10 \acp{ann} with a single hidden layer of 10 neurons using the $\tanh$ activation function on the same data.
The only difference between the training runs is the random seed, which affects the distribution of the data set into training and validation sets and the initialization of the weights and biases.
Data was generated using the IF97 backend \citep{wagner2000the} within CoolProp \citep{bell2014pure}.

The training for this and all other \acp{ann} described in this work is performed in TensorFlow \citep{abadi2016tensorflow} with the \ac{lm} implementation of \citet{dimarco2020tensorflow}.
Using \ac{lm} to train small \acp{ann} is preferable because it achieves higher accuracies faster and more robustly than first-order solvers such as Adam \citep{hagan1994training}.
In \cref{subsec:training_algorithm}, we further discuss why \ac{lm} is the superior training algorithm for our application.
We scale the data so that the input is in $\left[-1,1\right]$ and standardize the output to zero mean and unit standard deviation.
To prevent overfitting, we apply early stopping.

\begin{figure}[htbp]
    \centering
    \includegraphics{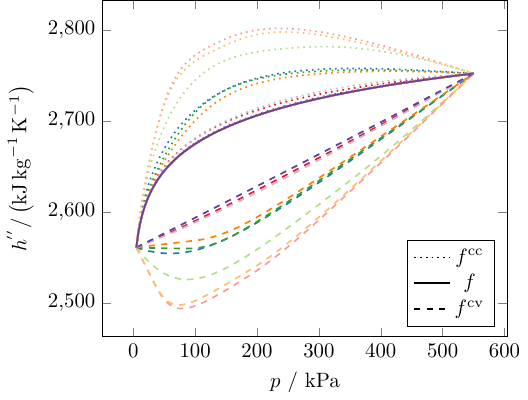}
    \caption{
        Output and convex/concave McCormick relaxations of 10 different \acp{ann} trained for predicting the saturated vapor enthalpy of water as a function of pressure over $\left[\qty{5}{\kilo\pascal}, \qty{550}{\kilo\pascal}\right]$.
        All \acp{ann} have a similar prediction quality, with \acp{mse} in the range \numrange{7.3e-8}{2.3e-7}.
    }
    \label{fig:Hvap_relax}
\end{figure}

In \cref{fig:Hvap_relax}, we plot the output of the trained \acp{ann} and their convex/concave relaxations.
All \acp{ann} reach a high accuracy; the \acp{mse} are in the range \numrange{7.3e-8}{2.3e-7} (computed on the scaled output data).
Thus, no difference in the \ac{ann} outputs is visually discernible.
However, the relaxation tightness varies strongly, with only 4 \acp{ann} having relaxations close to the envelope.
Loose convex relations correlate with loose concave relaxations.

\section{Method}\label{sec:method}

\subsection{Relaxation-Aware Training Procedure}\label{subsec:training_procedure}

Based on these results, we propose the following procedure to mitigate the risk of \ac{ann} training resulting in \acp{ann} with loose relaxations:
First, we select an \ac{ann} size so that a desired accuracy can be achieved.
This can be done either based on prior knowledge or by repeatedly training \acp{ann} with varying sizes.
For this study, we assume that a reasonable \ac{ann} size is known \textit{a priori}.
We scale the data as described above: each input is scaled to $\left[-1,1\right]$, and the output is standardized to have zero mean and unit standard deviation. 
We then repeat the training multiple times using the same architecture and data, and evaluate the convex and concave McCormick relaxations of the trained \ac{ann} at $N$ evaluation points $\bm{x}_n$ placed on an equidistant grid spanning the entire range covered by the training data.
Thus, the grid is identical for \acp{ann} trained on the same data.
We then compute a score representing the relaxation tightness for each \ac{ann}:
\begin{equation}
    \text{score} = \frac{1}{N}\sum_{n=1}^N \left(f_\ann^\text{cc}\left(\bm{x}_n\right) - f_\ann^\text{cv}\left(\bm{x}_n\right)\right)\,.
    \label{eq:score}
\end{equation}
Finally, we select the \ac{ann} with the tightest relaxations (i.e., the lowest score) for the optimization model.
For this study, we select $N=400$ for \acp{ann} with one- or two-dimensional inputs and $N=343=7^3$ for \acp{ann} with three-dimensional inputs.

\subsection{Training Algorithm}\label{subsec:training_algorithm}

In this subsection, we show why, for our use case, \ac{lm} is preferable to first-order training algorithms such as Adam.
For this, we consider an \ac{ann} that predicts the enthalpy of steam as a function of pressure and entropy.
This \ac{ann} is required in the hybrid models mvr-1e and mvr-2e.
We perform 10 independent training runs for varying sizes of the single hidden layer.
For Adam, we use the TensorFlow implementation and apply default settings.

\begin{figure}[htbp]
    \centering
    \tikzsetnextfilename{mse_adam_lm}
    \includegraphics{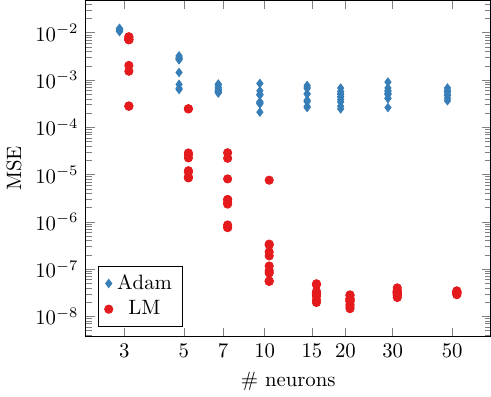}
    \caption{
        Comparison of Adam and \ac{lm} based on the \ac{mse} of \acp{ann} trained with the respective method.
        All \acp{ann} are trained on the same data (predicting the enthalpy of steam as a function of pressure and entropy).
        The data is generated with IF97 \citep{wagner2000the}.
        For better visibility, the data points are slightly offset to the left for Adam and slightly offset to the right for \ac{lm}.
    }
    \label{fig:MSE_Adam_LM}
\end{figure}

In \cref{fig:MSE_Adam_LM}, we plot the \ac{mse} achieved by these training runs.
For both training algorithms, we observe an initial increase in prediction accuracy as \ac{ann} size increases, which levels off at larger \ac{ann} sizes.
For Adam, we see no further accuracy gains after 10 neurons, and no training run achieves an \ac{mse} below \num{1e-4}.
For \ac{lm}, the accuracy improves up to 20 neurons.
Also, \qty{80}{\percent} of \ac{lm} training runs using only 5 neurons achieve an \acp{mse} lower than that of all Adam training runs.
The most accurate \acp{ann} trained by \ac{lm} are multiple orders of magnitude more accurate than \acp{ann} trained with Adam.
These findings align with \citet{taylor2022optimizing}.

The main disadvantage of \ac{lm} is its high computational cost; each iteration requires solving a linear system of size $n_p \times n_p$, where $n_p$ is the number of parameters (i.e., weights and biases) to be fitted.
For this, the computational and memory complexities are $\mathcal{O}(n_p^3)$ and $\mathcal{O}(n_p^2)$, respectively \citep{pan1991complexity}.
Thus, \ac{lm} is not applicable when $n_p$ is large.
However, in this work, we focus on hybrid models where the regression task for each \ac{ann} is simple.
Thus, small \acp{ann} are sufficient; at worst, $n_p$ is in the hundreds.
This makes \ac{lm} the by far superior choice for the training algorithm as we aim to reliably train a large number of small but accurate \acp{ann}.
For a discussion about ways to further improve the accuracy of shallow regression \acp{ann}, see \citet{michaud2023precision}.

\section{Results}\label{sec:results}
In this section, we investigate the effectiveness of the procedure by first optimizing a single trained \ac{ann} in \cref{subsec:peaks} and then optimizing hybrid models containing multiple \acp{ann} in \cref{subsec:hybrid}.
Note that the regression task of \cref{subsec:peaks} is still relatively easy, allowing us to efficiently train small \acp{ann} using second-order methods similar to the simple \acp{ann} required in hybrid models.
Further, as we optimize only a single \ac{ann} in \cref{subsec:peaks}, applying the relaxation-aware training procedure provides little benefit compared to the cost of repeated training.
Still, it allows an isolated investigation of the influence of the relaxation score on the computational performance of the \ac{dgo}.

\subsection{Peaks Function}\label{subsec:peaks}

\begin{figure}[htbp]
    \centering
    \includegraphics{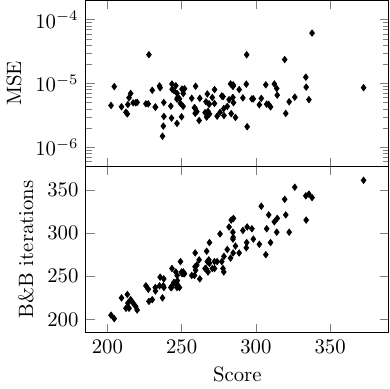}
    \caption{
        \Ac{mse} and number of \ac{bnb} iterations for \num{100} \acp{ann} with a single hidden layer of 50 neurons trained on the peaks function as shown in \eqref{eq:peaks}
    }
    \label{fig:peaks}
\end{figure}

\noindent
The peaks function as provided by MATLAB is commonly used as a test function for the \ac{dgo} of trained \acp{ann} \citep[e.g.,][]{schweidtmann2019deterministic,plate2026an}:
\begin{multline}\label{eq:peaks}
    z_\mathrm{peaks}(x_1,x_2) = 3 (1-x_1)^2 \exp (-x_1^2-(x_2+1)^2)\\
    - 10 (\frac{x_1}{5} - x_1^3 - x_2^5) \exp (-x^2-x_2^2) - \frac{1}{3} \exp (-(x_1+1)^2-x_2^2).
\end{multline}
We use \ac{lhs} to generate \num{5000} data points on the interval $\left[-3,3\right]^2$ and train \num{100} \acp{ann} with a single hidden layer that contains \num{50} neurons (a size that achieves a reasonable accuracy) using the $\tanh$ activation function:
\begin{equation*}
    z_{\mathrm{peaks},i}^\mathrm{\acs{ann}}(x_1,x_2) \approx z_\mathrm{peaks}(x_1,x_2),\quad (x_1,x_2)\in\left[-3,3\right]^2, \quad i = 1,\dots,100\,.
\end{equation*}
Then, we embed the trained \acp{ann} into separate optimization problems using the \ac{melon} toolbox \citep{schweidtmann2019deterministic} and solve the problem using our in-house open-source deterministic global solver \ac{maingo} \citep{bongartz2018maingo}:

\begin{equation*}
    \min_{(x_1,x_2)\in\left[-3,3\right]^2} z_{\mathrm{peaks},i}^\mathrm{\acs{ann}}(x_1,x_2), \quad i = 1,\dots,100\,.
\end{equation*}
In \cref{fig:peaks}, we plot the \ac{mse} and number of \ac{bnb} iterations required to reach global optimality for the trained \acp{ann} as a function of the relaxation score as shown in \eqref{eq:score}.
We investigate the number of iterations instead of the wall time as a measure of computational effort because the problem converges quickly ($<\qty{1}{\second}$), making wall time measurements susceptible to system performance variability due to differences in task scheduling and background processes.
We observe that the majority (\qty{95}{\percent}) of the \acp{ann} achieve an \ac{mse} smaller than \num{1e-5} with outliers up to \num{6.2e-5}.
No clear correlation between \ac{mse} and relaxation score is observable.
However, the relaxation score clearly affects the computational performance.
The \ac{ann} with the highest score requires more than \qty{75}{\percent} more \ac{bnb} iterations to prove global optimality than the \ac{ann} with the lowest score.

\subsection{Hybrid Models}\label{subsec:hybrid}
Next, we turn to hybrid models.
On the one hand, in these models, the \acp{ann} make up only a fraction of the model formulation, which might limit the influence of \ac{ann} relaxation tightness on computational performance.
On the other hand, loose \ac{ann} relaxations propagate through the model (including other \acp{ann}).
We select the following models, taken from our previous work \citep{luthje2025deterministic,luthje2026working}, as case studies:
\begin{itemize}
    \item mvr-1e: Cost minimization of a thermally-integrated \ac{mvr} with a single evaporator and a single compressor at $c_\mathrm{elec} = \qty{100}{\sieuro\per\mega\watt\per\hour}$ using nickel as construction material \citep{luthje2025deterministic}.
    \item mvr-2e: Cost minimization of a thermally-integrated \ac{mvr} with 2 evaporators and a single compressor at $c_\mathrm{elec} = \qty{100}{\sieuro\per\mega\watt\per\hour}$ using nickel as construction material \citep{luthje2025deterministic}.
    \item cb-es: \Ac{rte} maximization of a Rankine-based \ac{cb} using ethylene oxide as \ac{wf} for the \ac{hp} and sulfur dioxide as \ac{wf} for the \ac{orc} \citep{luthje2026working}.
    \item cb-er: \Ac{rte} maximization of a Rankine-based \ac{cb} using ethylene oxide as \ac{wf} for the \ac{hp} R1233zd(E) as \ac{wf} for the \ac{orc} \citep{luthje2026working}.
    \item cb-ri: \Ac{rte} maximization of a Rankine-based \ac{cb} using R1233zd(E) as \ac{wf} for the \ac{hp} and isobutene as \ac{wf} for the \ac{orc} \citep{luthje2026working}.
\end{itemize}

\noindent
These models are formulated as standard \acp{minlp}:
\begin{equation*}
    \begin{aligned}
        \min_{\bm{x}, \bm{y}}\  & f(\bm{x}, \bm{y})                                       \\
        \mathrm{s.t.}\quad      & \bm{h}(\bm{x}, \bm{y}) = \bm{0}                         \\
                                & \bm{g}(\bm{x}, \bm{y}) \leq \bm{0}                      \\
                                & \bm{x} \in \bm{X} \in \mathbb{IR}^{n_{\bm{x}}}          \\
                                & \bm{y} \in \bm{Y} \subsetneq \mathbb{Z}^{n_{\bm{y}}}\,.
    \end{aligned}
\end{equation*}
Since they follow the \ac{rs} modeling approach, the dimensionality of the optimization variables ($\bm{x}, \bm{y}$) and equality constraint functions ($\bm{h}$) is low, while the complexity of the objective function ($f$) and the constraint functions ($\bm{h}, \bm{g}$) is high.
The objective function and constraint functions are nested compositions of (multiple) \acp{ann} and mechanistic model functions.
These \acp{ann} replace thermodynamic property calculations (e.g., predicting the saturated vapor enthalpy as a function of pressure; see \cref{fig:Hvap_relax}).
In \cref{tab:info}, we summarize model characteristics of the case studies.
Some \acp{ann} are used multiple times in the respective hybrid models (with differing inputs).
In such cases, we still treat them as a single \ac{ann}. 
The input dimensionality of the \acp{ann} is mostly either 1 or 2.
The models mvr-1e and mvr-2e also use 2 \acp{ann} with 3 inputs.
For a detailed description of each model, we refer to \citet{luthje2025deterministic} for mvr-1e and mvr-2e, and to \citet{luthje2026working} for cb-es, cb-er, and cb-ri.

\begin{table}[htbp]
    \centering
    \caption{
        Information about the case studies
    }
    \label{tab:info}
    \begin{tabular}{c c c c c c c}
        \toprule
        Model  & $\dim(\bm{x})$ & $\dim(\bm{y})$ & $\dim(\bm{h}(\bm{x}, \bm{y}))$ & $\dim(\bm{g}(\bm{x}, \bm{y}))$ & \# \acp{ann} & \# Neurons per \ac{ann}             \\
        \midrule
        mvr-1e & 6              & 0              & 1                              & 27                             & 16           & 5 or 10 \\
        mvr-2e & 8              & 0              & 1                              & 41                             & 16           & 5 or 10 \\
        cb-es  & 9              & 1              & 1                              & 36                             & 18           & 5 or 10 \\
        cb-er  & 9              & 1              & 1                              & 36                             & 18           & 5 or 10 \\
        cb-ri  & 9              & 1              & 1                              & 36                             & 18           & 5 or 10 \\
        \bottomrule
    \end{tabular}
\end{table}

In the original studies \citep{luthje2025deterministic,luthje2026working}, we determined the required number of neurons for the single hidden layer by iteratively increasing the network size until a previously defined target \ac{mse} could be achieved after training.
For this study, however, we fix the \ac{ann} size based on these findings.
All hidden layers use the $\tanh$ activation function.
We repeat the training of all \acp{ann} 10 times.

\begin{figure}[htbp]
    \centering
    \includegraphics{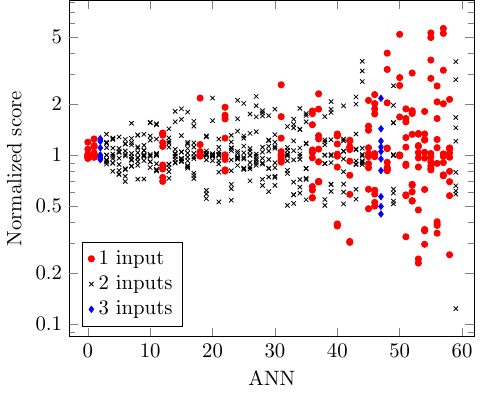}
    \caption{
        Score variation over the 10 training runs for all 60 \acp{ann} that the hybrid models require. 
        The score is normalized by dividing by the median of all scores of that specific \ac{ann}.
        We sort the \acp{ann} with increasing ratio of the largest score to the lowest score.
    }
    \label{fig:Hybrid_relax_score}
\end{figure}

In \cref{fig:Hybrid_relax_score}, we show the relaxation score of all trained \acp{ann}.
The observed variance of the relaxation scores varies with the \ac{ann}.
Looking at the ratio of largest score to smallest score, we see ratios ranging from \num{1.247728} to \num{28.922200}.

When considering the number of inputs, we see that, on average, \acp{ann} with a one-dimensional input show a larger spread of relaxation scores compared to \acp{ann} with a two-dimensional input.
Since there are only 2 \acp{ann} with a three-dimensional input, we cannot make any reliable statement about them.

We compare 3 \ac{ann} selection strategies:
\begin{enumerate}
    \item \emph{Best score}: For every \ac{ann} required by the hybrid model formulation, we choose the trained \ac{ann} with the lowest score.
    This is the proposed method of this work.
    \item \emph{Default}: We set up 10 optimization models where the $i$th model uses the $i$th trained \ac{ann} for every required \ac{ann}.
          This corresponds to multiple runs of the default procedure: train a single \ac{ann} (ignoring its relaxation tightness) and use it for the hybrid model.
    \item \emph{Worst score}: For every \ac{ann} required by the hybrid model formulation, we choose the trained \ac{ann} with the largest score.
          This represents a worst-case scenario for the \emph{Default} selection strategy.
\end{enumerate}
All optimization runs are performed using \ac{maingo} v0.10.2, running in parallel on 24 cores of a CLAIX-2023 node of the RWTH \ac{hpc}, with a \qty{30}{\minute} wall time limit.
We perform \num{50} local searches during the initial multistart and set a relative optimality gap of \qty{1}{\percent}.
All other \ac{maingo} settings are at their default values.

\begin{figure}[htbp]
    \centering
    \includegraphics{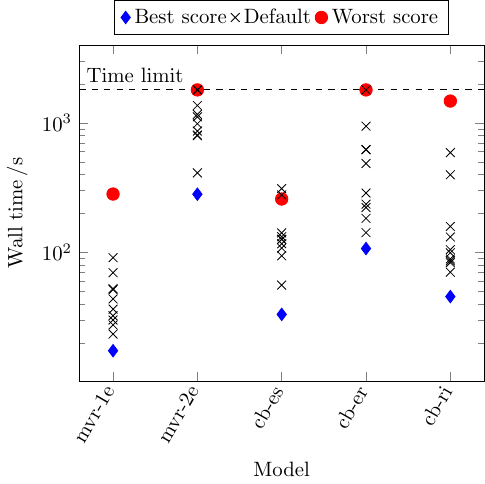}
    \caption{
        Computational results of the \ac{ann} selection strategies for the hybrid models
    }
    \label{fig:Hybrid_results}
\end{figure}

In \cref{fig:Hybrid_results}, we show the resulting wall times for the 5 case studies investigated.
In \cref{tab:geom_mean}, we show the scaled geometric means for the 3 methods considered.
Ignoring the relaxation score (\emph{Default}) leads to a distribution of wall times in which the fastest and slowest runs differ by a factor of 3.9 (mvr-1e) to 12.7 (cb-er).
For mvr-2e and cb-er, respectively, 1 and 2 runs do not converge within the \qty{30}{\minute} time limit.
The remaining relative gaps range from \qtyrange{4}{14}{\percent}.
Selecting the \acp{ann} with the lowest score (\emph{Best score}) results in the best observed computational performance across all models.
Compared to the \emph{Default} method's average wall time, we observe speedups between 2.6 (mvr-1e) and 5.2 (cb-er), with a geometric mean of \num{3.3}.
Even compared to the fastest \emph{Default} runs, we achieve speedups between 1.3 and 1.7 (geometric mean: \num{1.47}).
Compared to the slowest \emph{Default} runs, we observe speedups between \num{5.2} and \num{16.8} (geometric mean: \num{9.3}).
Finally, compared to the worst-case scenario (i.e., the \emph{Worst score} method, where we manually select the \acp{ann} with the highest score), the proposed method achieves speedups between 6.4 and 32.4 (geometric mean: \num{13.5}).
For mvr-2e and cb-er, the \emph{Worst score} runs do not converge (the remaining gap is \qty{42}{\percent} and \qty{16}{\percent}, respectively).
For cb-es, the \emph{Worst score} run converges faster than the slowest \emph{Default} run.
This indicates that the relaxation score we propose does not perfectly predict the computational performance of the \ac{dgo}.
One reason for this might be that we compute the relaxation score over the training data range, which may be much broader than the input range used in the optimization model.

\begin{table}[htbp]
    \centering
    \caption{
        Scaled geometric mean of wall times of the investigated methods
    }
    \label{tab:geom_mean}
    \begin{tabular}{@{}
            *{4}{S[table-format=1.2,round-mode=places,round-precision=2]}
                *{1}{S[table-format=2.2,round-mode=places,round-precision=2]}
            @{}}
        \toprule
        {\multirow{2}{*}{\emph{Best score}}} & \multicolumn{3}{c}{\emph{Default}} & {\multirow{2}{*}{\emph{Worst score}}}                                          \\
        \cmidrule(lr){2-4}
                                             & {Fastest}                          & {Average}                             & {Slowest}         &                    \\
        \midrule
        1.000000000                          & 1.4661434684743189                 & 3.3195742961338617                    & 9.275148271475413 & 13.468396079155477 \\
        \bottomrule
    \end{tabular}
\end{table}

\section{Conclusion and Outlook}\label{sec:conclusion}
\glsresetall
We showed that repeated \ac{ann} training with identical \ac{ann} structure and data can produce trained \acp{ann} that differ significantly in relaxation tightness while maintaining comparable prediction quality.
We also showed that these differences in relaxation tightness affect the computational performance of the \ac{dgo} for models with these trained \acp{ann} embedded.
We introduced a simple procedure to compute a score that represents relaxation tightness and showed that it can predict the computational performance of the \ac{dgo}.
Based on these findings, we proposed a procedure that repeats \ac{ann} training multiple times and selects the \ac{ann} with the lowest score.
We selected 5 hybrid models from \citet{luthje2025deterministic,luthje2026working} as case studies to evaluate the procedure.

The proposed procedure achieved a speedup of \num{3.3} compared with ignoring the relaxation tightness during the \ac{ann} selection.
Also, the procedure protects against worst-case scenarios in which the training of most or all \acp{ann} results in loose relaxations.
Compared to these scenarios, the speedup is \num{13.5}.
This speedup comes at the cost of increased computational time for \ac{ann} training.
However, the training can be easily parallelized.
The additional training time can also be reduced by repeating the training less often, which would then likely increase the time required for the \ac{dgo}.
The optimal trade-off, which depends on the model and application considered, needs to be found.

Further research into heuristics such as weight regularization or pruning could further improve \ac{ann} relaxation tightness.
Also, loss functions that directly include information about the relaxation tightness for training \citep[e.g.,][]{tsay2026relaxationinformed} could be extended to the $\tanh$ activation function.
Such methods would likely reduce the spread of relaxation tightness observed by training multiple \acp{ann} of the same structure on the same data.
Thus, fewer repeated training runs might be required.


\clearpage
\section{Statements and Declarations}
\label{sec:statements_and_declarations}

\subsection{Funding}
\label{sec:funding}
This work has received funding by the Kopernikus project SynErgie by the Federal Ministry of Research, Technology and Space (BMFTR).

\subsection{Competing Interests}
\label{sec:competing_interests}
The authors have no competing interests to declare that are relevant to the content of this article.

\subsection{Author Contributions}
\label{sec:author_contributions}
Both authors contributed to the study conception and design.
Jannik Lüthje implemented the relaxation-aware training algorithm, trained the \acp{ann}, performed the optimization runs, and evaluated the results.
The first draft of the manuscript was written by Jannik Lüthje.
Alexander Mitsos commented on previous versions of the manuscript.
Both authors read and approved the final manuscript.
Alexander Mitsos supervised the work.

\subsection{Data Availability}
\label{sec:data_availability}
The optimization problem formulations, the data for \ac{ann} training, the code for training the \acp{ann}, the trained \acp{ann}, and the results of the optimization runs are publicly available under \href{http://permalink.avt.rwth-aachen.de/?id=881093}{http://permalink.avt.rwth-aachen.de/?id=881093}.

\subsection{Further Acknowledgements}
\label{sec:further_acknowledgements}
The authors gratefully acknowledge the financial support of the Kopernikus project SynErgie by the Federal Ministry of Research, Technology and Space (BMFTR) and the project supervision by the project management organization Projektträger Jülich (PtJ).
Computations were performed with computing resources granted by RWTH Aachen University.

\clearpage
\appendix
\glsunsetall                                   

\bibliographystyle{plainnat} 
\bibliography{literature}                                      

@article{bell2014pure,
  author  = {Bell, Ian H. and Wronski, Jorrit and Quoilin, Sylvain and Lemort, Vincent},
  year    = {2014},
  title   = {{Pure and Pseudo-pure Fluid Thermophysical Property Evaluation and  the Open-Source Thermophysical Property Library CoolProp}},
  pages   = {2498--2508},
  volume  = {53},
  number  = {6},
  journal = {{Industrial {\&} Engineering Chemistry Research}},
  doi     = {10.1021/ie4033999}
}

@article{plate2026an,
  author   = {Plate, Christoph and Hahn, Mirko and Klimek, Alexander and Ganzer, Caroline and Sundmacher, Kai and Sager, Sebastian},
  year     = {2026},
  title    = {{An analysis of optimization problems involving ReLU neural networks}},
  pages    = {1--33},
  journal  = {{Optimization and Engineering}},
  doi      = {10.1007/s11081-026-10075-8}
}

@article{michaud2023precision,
 author = {Michaud, Eric J. and Liu, Ziming and Tegmark, Max},
 year = {2023},
 title = {{Precision Machine Learning}},
 pages = {175},
 volume = {25},
 number = {1},
 journal = {{Entropy}},
 doi = {10.3390/e25010175}
}

@misc{taylor2022optimizing,
 author = {Taylor, John and Wang, Wenyi and Bala, Biswajit and Bednarz, Tomasz},
 year = {2022},
 title = {{Optimizing the optimizer for data driven deep neural networks and physics informed neural networks}},
 url = {https://arxiv.org/pdf/2205.07430}
}

@article{wagner2000the,
  author   = {Wagner, W. and Cooper, J. R. and Dittmann, A. and Kijima, J. and Kretzschmar, H.-J. and Kruse, A. and Mare{\v{s}}, R. and Oguchi, K. and Sato, H. and St{\"o}cker, I. and {\v{S}}ifner, O. and Takaishi, Y. and Tanishita, I. and Tr{\"u}benbach, J. and Willkommen, Th.},
  year     = {2000},
  title    = {{The IAPWS Industrial Formulation 1997 for the Thermodynamic Properties of Water and Steam}},
  pages    = {150--184},
  volume   = {122},
  number   = {1},
  journal  = {{Journal of Engineering for Gas Turbines and Power}},
  doi      = {10.1115/1.483186}
}

@article{lastrucci2027pruning,
 author = {Lastrucci, Giacomo and Karia, Tanuj and Schulte, Victor and Bongartz, Dominik and Schweidtmann, Artur M.},
 year = {2027},
 title = {{Pruning for efficient deterministic global optimization over trained ReLU neural networks}},
 pages = {109972},
 volume = {217},
 journal = {{Computers {\&} Chemical Engineering}},
 doi = {10.1016/j.compchemeng.2026.109972}
}

@article{pistikopoulos2024advanced,
  author   = {Pistikopoulos, Efstratios N. and Tian, Yuhe},
  year     = {2024},
  title    = {{Advanced Modeling and Optimization Strategies for Process Synthesis}},
  pages    = {81--103},
  volume   = {15},
  number   = {1},
  journal  = {{Annual review of chemical and biomolecular engineering}},
  doi      = {10.1146/annurev-chembioeng-100522-112139}
}

@misc{tsay2026relaxationinformed,
  author   = {Tsay, Calvin},
  year     = {2026},
  title    = {{Relaxation-Informed Training of Neural Network Surrogate Models}},
  url      = {https://arxiv.org/pdf/2604.22746}
}

@article{carrasco2026tightening,
  author   = {Carrasco, Pablo and Mu{\~n}oz, Gonzalo},
  year     = {2026},
  title    = {{Tightening convex relaxations of trained neural networks}},
  journal  = {{Mathematical Programming}},
  doi      = {10.1007/s10107-026-02363-z}
}

@misc{witte2026deterministic,
  author = {Witte, Clara and L{\"u}thje, Jannik T. and Schulte, Victor and Mitsos, Alexander and Bongartz, Dominik},
  year   = {2026},
  title  = {{Deterministic global optimization with trained neural networks: What is the benefit of the envelope of single neurons?}},
  url    = {https://optimization-online.org/?p=30062}
}

@article{mccormick1976computability,
  author   = {McCormick, Garth P.},
  year     = {1976},
  title    = {{Computability of global solutions to factorable nonconvex programs: Part I --- Convex underestimating problems}},
  pages    = {147--175},
  volume   = {10},
  number   = {1},
  journal  = {{Mathematical Programming}},
  doi      = {10.1007/BF01580665}
}

@article{hagan1994training,
  author   = {Hagan, M. T. and Menhaj, M. B.},
  year     = {1994},
  title    = {{Training feedforward networks with the Marquardt algorithm}},
  pages    = {989--993},
  volume   = {5},
  number   = {6},
  journal  = {{IEEE Transactions on Neural Networks}},
  doi      = {10.1109/72.329697}
}

@article{hansen1990neural,
  author   = {Hansen, L. K. and Salamon, P.},
  year     = {1990},
  title    = {{Neural network ensembles}},
  pages    = {993--1001},
  volume   = {12},
  number   = {10},
  journal  = {{IEEE Transactions on Pattern Analysis and Machine Intelligence}},
  doi      = {10.1109/34.58871}
}

@article{bradley2022perspectives,
  author   = {Bradley, William and Kim, Jinhyeun and Kilwein, Zachary and Blakely, Logan and Eydenberg, Michael and Jalvin, Jordan and Laird, Carl and Boukouvala, Fani},
  year     = {2022},
  title    = {{Perspectives on the integration between first-principles and data-driven modeling}},
  pages    = {107898},
  volume   = {166},
  journal  = {{Computers {\&} Chemical Engineering}},
  doi      = {10.1016/j.compchemeng.2022.107898}
}

@misc{dimarco2020tensorflow,
  author   = {{Di Marco}, Fabio},
  year     = {2020},
  title    = {{Tensorflow implementation of Levenberg-Marquardt training algorithm}},
  url      = {https://github.com/fabiodimarco/tf-levenberg-marquardt},
  urldate  = {2024-05-15}
}

@misc{abadi2016tensorflow,
  author   = {Abadi, Mart{\'i}n and Agarwal, Ashish and Barham, Paul and Brevdo, Eugene and Chen, Zhifeng and Citro, Craig and Corrado, Greg S. and Davis, Andy and Dean, Jeffrey and Devin, Matthieu and Ghemawat, Sanjay and Goodfellow, Ian and Harp, Andrew and Irving, Geoffrey and Isard, Michael and Jia, Yangqing and Jozefowicz, Rafal and Kaiser, Lukasz and Kudlur, Manjunath and Levenberg, Josh and Mane, Dan and Monga, Rajat and Moore, Sherry and Murray, Derek and Olah, Chris and Schuster, Mike and Shlens, Jonathon and Steiner, Benoit and Sutskever, Ilya and Talwar, Kunal and Tucker, Paul and Vanhoucke, Vincent and Vasudevan, Vijay and Viegas, Fernanda and Vinyals, Oriol and Warden, Pete and Wattenberg, Martin and Wicke, Martin and Yu, Yuan and Zheng, Xiaoqiang},
  date     = {2016-03-14},
  year     = {2016},
  title    = {{TensorFlow: Large-Scale Machine Learning on Heterogeneous Distributed  Systems}},
  url      = {http://arxiv.org/pdf/1603.04467}
}

@misc{bongartz2018maingo,
  author      = {Bongartz, D. and Najman, J. and Sass, S. and Mitsos, Alexander},
  year        = {2018},
  title       = {{MAiNGO -- McCormick-based Algorithm for mixed-integer Nonlinear Global Optimization}},
  url         = {http://permalink.avt.rwth-aachen.de/?id=729717},
  institution = {{Process Systems Engineering (AVT.SVT), RWTH Aachen University}}
}

@book{bishop2006pattern,
  author    = {Bishop, Christopher M.},
  year      = {2006},
  title     = {{Pattern recognition and machine learning}},
  url       = {https://www.microsoft.com/en-us/research/publication/pattern-recognition-machine-learning/},
  address   = {New York, NY},
  publisher = {{Springer Science+Business Media LLC}},
  series    = {{Information Science and Statistics}}
}

@article{luthje2026working,
  author   = {L{\"u}thje, Jannik T. and Langiu, Marco and Mitsos, Alexander},
  year     = {2026},
  title    = {{Working fluid screening for ORC-based Carnot batteries by deterministic global optimization of design and nominal operation}},
  pages    = {587--616},
  volume   = {27},
  number   = {1},
  journal  = {{Optimization and Engineering}},
  doi      = {10.1007/s11081-025-10026-9}
}

@article{psichogios1992a,
  author   = {Psichogios, Dimitris C. and Ungar, Lyle H.},
  journal  = {AIChE Journal},
  title    = {{A hybrid neural network--first principles approach to process modeling}},
  year     = {1992},
  number   = {10},
  pages    = {1499--1511},
  volume   = {38},
  doi      = {10.1002/aic.690381003},
}

@article{kahrs2007the,
  author   = {Kahrs, O. and Marquardt, W.},
  journal  = {Chemical Engineering and Processing: Process Intensification},
  title    = {{The validity domain of hybrid models and its application in process optimization}},
  year     = {2007},
  number   = {11},
  pages    = {1054--1066},
  volume   = {46},
  doi      = {10.1016/j.cep.2007.02.031},
}

@article{luthje2025deterministic,
  author  = {L{\"u}thje, Jannik T. and Perrey, Karen and Schie{\ss}er, Yuliya and Bulan, Andreas and Mitsos, Alexander},
  journal = {{Industrial {\&} Engineering Chemistry Research}},
  title   = {{Deterministic Global Optimization of Mechanical Vapor Recompression for Brine Concentration in Chlor-Alkali Electrolysis}},
  year    = {2025},
  number  = {44},
  pages   = {21183--21195},
  volume  = {64},
  doi     = {10.1021/acs.iecr.5c02189}
}

@article{asprion2019gray,
  author   = {Asprion, Norbert and B{\"o}ttcher, Roger and Pack, Robert and Stavrou, Marina--Eleni and H{\"o}ller, Johannes and Schwientek, Jan and Bortz, Michael},
  journal  = {Chemie Ingenieur Technik},
  title    = {{Gray--Box Modeling for the Optimization of Chemical Processes}},
  year     = {2019},
  number   = {3},
  pages    = {305--313},
  volume   = {91},
  doi      = {10.1002/cite.201800086},
}

@article{winz2021surrogate,
  author   = {Winz, Joschka and Nentwich, Corina and Engell, Sebastian},
  journal  = {Chemie Ingenieur Technik},
  title    = {{Surrogate Modeling of Thermodynamic Equilibria: Applications, Sampling and Optimization}},
  year     = {2021},
  number   = {12},
  pages    = {1898--1906},
  volume   = {93},
  doi      = {10.1002/cite.202100092},
}

@article{mcbride2019overview,
  author   = {McBride, Kevin and Sundmacher, Kai},
  journal  = {Chemie Ingenieur Technik},
  title    = {{Overview of Surrogate Modeling in Chemical Process Engineering}},
  year     = {2019},
  number   = {3},
  pages    = {228--239},
  volume   = {91},
  doi      = {10.1002/cite.201800091},
}

@article{ceccon2022omlt,
  author  = {Ceccon, F. and Jalving, J. and Haddad, J. and Thebelt, A. and Tsay, C. and Laird, C. D. and Misener, R.},
  journal = {Journal of Machine Learning Research},
  title   = {{OMLT: Optimization {\&} Machine Learning Toolkit}},
  year    = {2022},
  number  = {349},
  pages   = {1--8},
  volume  = {23},
  url     = {http://jmlr.org/papers/v23/22-0277.html},
}

@article{zhang2024augmenting,
  author   = {Zhang, Shiqiang and Campos, Juan S. and Feldmann, Christian and Sandfort, Frederik and Mathea, Miriam and Misener, Ruth},
  journal  = {{Computers {\&} Chemical Engineering}},
  title    = {{Augmenting optimization-based molecular design with graph neural networks}},
  year     = {2024},
  pages    = {108684},
  volume   = {186},
  doi      = {10.1016/j.compchemeng.2024.108684},
}

@article{schweidtmann2019deterministic,
  author    = {Schweidtmann, Artur M. and Mitsos, Alexander},
  journal   = {{Journal of Optimization Theory and Applications}},
  title     = {{Deterministic Global Optimization with Artificial Neural Networks Embedded}},
  year      = {2019},
  number    = {3},
  pages     = {925--948},
  volume    = {180},
  doi       = {10.1007/s10957-018-1396-0},
  publisher = {Springer Nature America, Inc},
  url       = {https://link.springer.com/article/10.1007/s10957-018-1396-0}
}

@article{schweidtmann2019deterministicb,
  author    = {Schweidtmann, Artur M. and Huster, Wolfgang R. and L{\"u}thje, Jannik T. and Mitsos, Alexander},
  journal   = {{Computers {\&} Chemical Engineering}},
  title     = {{Deterministic global process optimization: Accurate (single-species) properties via artificial neural networks}},
  year      = {2019},
  pages     = {67--74},
  volume    = {121},
  doi       = {10.1016/j.compchemeng.2018.10.007},
  publisher = {Elsevier {BV}},
}

@incollection{pan1991complexity,
 author = {Pan, Victor},
 title = {{Complexity of Algorithms for Linear Systems of Equations}},
 pages = {27--56},
 publisher = {Springer},
 series = {{NATO ASI Series, Series F}},
 editor = {Spedicato, Emilio},
 booktitle = {{Computer Algorithms for Solving Linear Algebraic Equations}},
 year = {1991},
 address = {Berlin and Heidelberg},
 doi = {10.1007/978-3-642-76717-3_2}
}

@incollection{huster2019impact,
  author    = {Huster, Wolfgang R. and Schweidtmann, Artur M. and Mitsos, Alexander},
  booktitle = {Proceedings of the 9th International Conference on Foundations of Computer-Aided Process Design},
  publisher = {Elsevier},
  title     = {Impact of Accurate Working Fluid Properties on the Globally Optimal Design of an Organic Rankine Cycle},
  year      = {2019},
  editor    = {Salvador Garcia Muñoz and Carl D. Laird and Matthew J. Realff},
  pages     = {427-432},
  series    = {Computer Aided Chemical Engineering},
  volume    = {47},
  doi       = {https://doi.org/10.1016/B978-0-12-818597-1.50068-0},
}

@misc{paszke2019pytorch,
 author = {Paszke, Adam and Gross, Sam and Massa, Francisco and Lerer, Adam and Bradbury, James and Chanan, Gregory and Killeen, Trevor and Lin, Zeming and Gimelshein, Natalia and Antiga, Luca and Desmaison, Alban and K{\"o}pf, Andreas and Yang, Edward and DeVito, Zach and Raison, Martin and Tejani, Alykhan and Chilamkurthy, Sasank and Steiner, Benoit and Fang, Lu and Bai, Junjie and Chintala, Soumith},
 year = {2019},
 title = {{PyTorch: An Imperative Style, High-Performance Deep Learning Library}},
 url = {https://arxiv.org/pdf/1912.01703}
}

@inproceedings{danforesee1997gaussnewton,
 author = {{Dan Foresee}, F. and Hagan, M. T.},
 title = {{Gauss-Newton approximation to Bayesian learning}},
 pages = {1930-1935 vol.3},
 volume = {3},
 booktitle = {{Proceedings of International Conference on Neural Networks (ICNN'97)}},
 year = {1997},
 doi = {10.1109/ICNN.1997.614194}
}

\end{document}